\documentclass[11pt]{article}
\usepackage{amsmath,amssymb}
\usepackage{graphicx}
\usepackage{hyperref}
\usepackage{authblk}

\newtheorem{thm}{Theorem}

\newtheorem{cor}{Corollary}
\newtheorem{rem}{Remark}

\newtheorem{ex}{Example}
\usepackage{breqn}

\title{On invariants and radii of Steiner chains}
\author[]{A.Diakvnishvili}
\affil[]{Faculty of Business,Technology and Education, Ilia State University, Tbilisi, Georgia}
\date{\today}

\begin{document}
	
	\maketitle
	
	\begin{abstract}
	Motivated by the solution of Descartes famous problem on the chains of tangent circles given by D.Mathews and O.Zymaris, we reformulate the Pedoe feasibility criterion for Steiner porism in terms of the first two moments of curvatures. Specifically, we compute the first two invariant moments of curvatures of poristic Steiner chains and determine the areal of all feasible pairs of these invariants. Moreover, we give an analytic expression for the radii of Steiner circles and compute the mean values of poristic radii and curvatures. Several  related observations and comments are also given.
	\end{abstract}

    \vspace*{0.25cm}\noindent{\small {\bf Keywords and phrases}:
	{Steiner chain, parent circles, Steiner porism, poristic Steiner chains, Descartes' circle theorem, invariant moments of curvatures, algebraic relations between invariants, mean value of poristic radius}
	
	\vspace*{0.25cm}\noindent{\small {\bf MSC 2010:} {52C35,  32S40.}}
	
\section{Introduction}\label{sec1}

A classical problem of Descartes discussed in his letters to Princess Palatine Elisabeth of Bohemia between 1643 and 1649 (cf. \cite{par}), in modern terms, is concerned with the characterization of $n$-tuples of positive numbers which appear as the radii of a chain of externally tangent circles forming the so-called {\it $n$-flower} \cite{mazy}, which means that there exists a circle externally tangent to the circles considered. For brevity, we refer to this problem as Descartes Flower Problem (DFP). For $n=3$, the answer is trivial: any triple of positive numbers yields a solution to DFP. For arbitrary $n\geq 4$, general necessary conditions were given in a seminal paper by  D.Mathews and O.Zymaris \cite{mazy}. Further related results in the context of circle packings can be found in preprint \cite{mazy2}.\\

In the case of Steiner $4$-chains, similar problems have been discussed in a prize-winning paper of K.Kiradjiev of Oxford University \cite{kir}.  K. Kiradjiev described an approach based on the use of M\"obius transformations and gave conditions for a quadruple of positive numbers to coincide with a quadruple of curvatures of the circles forming a Steiner $4$-chain \cite{kir}. However the discussion in \cite{kir} is rather brief and the proof that given conditions yield a genuine criterion is only outlined without giving the full detail. One of the aims of the present note is to give some results which enable us to develop a rigorous solution to the same problem based on the use of invariants of Steiner chains introduced in a recent paper of R.Schwartz and S.Tabachnikov \cite{scta}. To this end we reformulate the Pedoe feasibility criterion for Steiner porism in terms of the first two moments of curvatures of poristic circles and compute the mean values of poristic radii and curvatures in terms of the radii of parent circles of porism . \\

The paper is organized in the following way. In Section 2 we present the necessary background on the invariants of Steiner chains studied in \cite{lamawi, scta}. In Section 3 we give the explicit formulas for the first two invariant bending moments of Steiner $k$-chains (Theorem 1) and express the Pedoe feasibility criterion \cite{ped} in terms of the first two bending moments (Theorem 2), which plays a crucial role in our approach. In the fourth section we give an analytic expression for the radii of Steiner circles (Theorem 3) and compute the mean value of poristic radius and curvature (Theorems 4, 5). This enables us to express Pedoe's feasibility criterion in terms of those two mean values and yields a solution to the feasibility problem for radii of Steiner $4$-chains studied in \cite{kir}. The last section contains remarks on possible generalizations and research directions suggested by our results.

\section{Background on Steiner chains}\label{sec2}

As usual the term {\it Steiner $n$-chain} refers to a sequence of non-intersecting circles $\delta_i, i=1, \ldots, n,$ in Euclidean plane such that the circles with adjacent indices $mod\, n$ are externally tangent, each of $\delta_i$ is externally tangent to a fixed circle $\gamma$ and internally tangent to another fixed circle $\Gamma$ containing $\gamma$ in its interior disk (see Fig.~\ref{graph1} for $n=4$). The nested circles $\gamma$ and $\Gamma$ are called the {\it parent circles} of the Steiner chain considered \cite{ped, scta}. If the inner circle $\gamma$ contains the center $\Omega$ of the outer circle $\Gamma$, this pair of parent circles is called {\it exact}. For such pairs of parent circles, certain results have more simple form and proofs. Steiner chains is a classical topic discussed in many papers, in particular, in the context of {\it Steiner porism} (see, e.g., \cite{ped, scta, bisa, bidi}) which is in the focus of our discussion.

\begin{figure}[htbp]
	\centering 
	\includegraphics[width=0.5\textwidth]{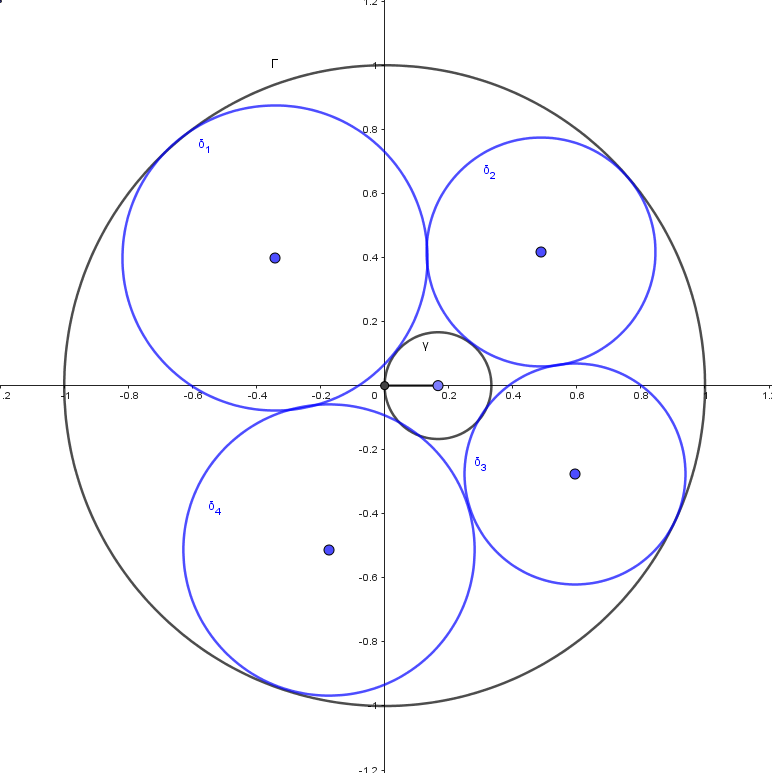}
	\caption{A Steiner $4$-chain}
	\label{graph1}
\end{figure}

The aforementioned Steiner porism states that there exists a one-dimensional family of Steiner $n$-chains having the same parent circles \cite{ber,ped}. By a way of analogy with the Poncelet porism \cite{ber} a collection of Steiner $n$-chains with the fixed parent circles will be called {\it poristic Steiner $n$-chains}. This setting suggests, in particular, several extremal problems for poristic Steiner $n$-chains with the fixed parent circles. In particular, a natural extremal problem concerned with the sum of areas of poristic Steiner $4$-chains was studied in a prize-winning paper of K.Kiradjiev \cite{kir}. The results of K.Kiradjiev have been generalized in a joint paper of G.Bibileishvili and A.Diakvnishvili \cite{bidi}. The papers \cite{bidi,kir} as well as the already mentioned paper of D.Mathews and O.Zymaris \cite{mazy} served as an impetus for the research which led to the results given in the present paper. \\

\begin{rem}
	We add that triples of pairwise externally tangent circles, sometimes called ''kissing circles'', were historically the first source of Steiner chains. Such triples always have parent circles and yield Steiner porisms of order three. The famous Descartes' circle theorem enables one to compute the curvatures of the parent circles in terms of the curvatures of the three given ''kissing circles'' \cite{scta}. In particular, any triangle $\triangle$ in Euclidean plane yields a triple of kissing circles with the centers at its vertices. These circles are sometimes called the {\it Soddy circles} of triangle $\triangle$. Their radii are readily expressed through the sides of triangle $\triangle$. So one can compute all invariants of the arising poristic Steiner chains in terms of the sides of $\triangle$.
\end{rem}

\section{Pedoe relations in terms of bending invariants}\label{sec3}

Let $k\geq 3$ be a natural number and $(R, r, d)$ with $R>r$ be a triple of positive numbers satisfying the following relation, called {\it $k$-th Pedoe relation}:

\begin{equation} \label{pedoe-n}
	d^2 =(R-r)^2-4qRr,
\end{equation}
where $q=\tan^2(\frac{\pi}{k})$. The inequality $(R-r)^2-4qRr>0$ is called {\it $k$-th Pedoe condition}. It is known that such a triple defines a poristic system of Steiner $k$-chains with the parent circles having radii $R, r$ and the distance between their centers equal to $d$ (see, e.g., \cite{ped}). We will say that this is a pair of parent circles of order $n$ with the gauge $(R,r,d)$. The number $d$ will be called the {\it gap} of parent circles. Denote by $a= \frac{1}{r}, A=-\frac{1}{R}$ the so-called {\it bends} (signed curvatures) of the parent circles. Following \cite{scta}, for each Steiner $k$-chain $G$ and natural number $n$, we define the $n$-th {\it bending moment} $I_n^{(k)}(G)$ of chain $G$ as
\begin{equation} \label{bendingmoments1}
	I_n^{(k)}(G) = \sum_{j=1}^k b_j^n,
\end{equation}
where $b_j$ are the bends of the circles in $G.$ As was shown in \cite{scta}, the first $k-1$ bending moments $I_n^{(k)}(G)$ are invariant in a poristic family of poristic Steiner $k$-chains with the given parent circles, so we denote them simply by $I_n^{(k)} = I_n^{(k)}(R,r,d)$ and call $I_n^{(k)}$ the {\it invariant bending moments} of poristic Steiner chains. Clearly, they can be expressed through radii $R, r$ of the parent circles or, equivalently, through their bends (signed curvatures) $A, a$. For $k=4$, the explicit formulas for the invariant bending moments $I_j^{(4)}, j=1,2,3,$ have been obtained in \cite{bidi} using some general results given in \cite{yiu}. It should be noted that this task was not considered neither in \cite{scta}, nor in \cite{yiu}. We give  general formulas for the first two bending invariants, which generalize the formulas given in \cite{bidi}.   

\begin{thm} \label{invariants}
	For a given triple $(R, r, d)$ satisfying the  $k$-th Pedoe relation, the first two bending invariants are given by
	
	\begin{equation}\label{invariant1}
		I_1^{(k)} = \frac{1}{2}k\cot^2\left({\frac{\pi}{k}}\right)\frac{(R-r)}{Rr},
	\end{equation}
	
	\begin{equation}\label{invariant2}
		I_2^{(k)} = \frac{1}{2}k\cot^2\left(\frac{\pi}{k}\right) \left[ \frac{3}{4}\cot^2\left(\frac{\pi}{k}\right) \left(\frac{R-r}{Rr}\right)^2 -\frac{1}{Rr} \right].
	\end{equation}
	
\end{thm}

The above relations are probably known and can be verified using the explicit formula for the poristic radius given in Theorem 3 below, which is especially simple in the case of 
exact parent circles.

The same invariants can now be expressed in terms of the bends of parent circles $A=-\frac{1}{R},a=\frac{1}{r}$ as follows \cite{bidi,dikh}.

\begin{cor} \label{c1}
	\begin{equation} \label{moment1}
		I_1^{(k)} =\frac{1}{2}k\cot^2\left(\frac{\pi}{k}\right)(A+a),
	\end{equation}
	
	\begin{equation} \label{moment2}
		I_2^{(k)} = \frac{1}{2}k\cot^2\left(\frac{\pi}{k}\right)
		\left[\frac{3}{4}\cot^2\left(\frac{\pi}{k}\right)(A+a)^2+Aa\right],
	\end{equation}
	
\end{cor}

As was observed in \cite{bidi}, the above formulas can be used to express the bends of parent circles of a Steiner chain through the first two bending invariants $I_1, I_2$. Below we give the corresponding explicit formulas and establish the exact areal of the pairs $I_1, I_2$ for Steiner $k$-chains, which is the first main result of this paper. \\

Namely, formally expressing the bends $A, a$ from the equations (\ref{moment1}),
(\ref{moment2}) we get the following expressions:

\begin{cor} \label{c2}
	The following formulas hold for the admissible vales of $I_1, I_2$
	
	\begin{equation} \label{a}
		a=\frac{I_1q+\sqrt{q^2I_1^2-2kqI_2+3qI_1^2}}{k},
	\end{equation}
	\begin{equation} \label{A}
		A=\frac{I_1q-\sqrt{q^2I_1^2-2kqI_2+3qI_1^2}}{k}.
	\end{equation}
\end{cor}

where $q=\tan^2\left(\frac{\pi}{k}\right)$. \\

{\bf Proof.}
We consider the pair of equations (\ref{moment1}, \ref{moment2}) as a system of equations for $a$ and $A$. Solving it we get the above mentioned formulas. \\

Notice that the choice of the signs in the above formulas is dictated by the above definition of bends as signed curvatures. This done, we determine the feasibility domain of these expressions using the $k$-th Pedoe condition, which yields the following result.

\begin{thm} \label{areal1}
	The areal of all feasible pairs $I_1, I_2$ for Steiner $k$-chains coincides with the following domain
	\begin{equation}\label{invariantsareal}
		\{I_1>0, I_2>0,\frac{2k}{3}I_2<I_1^2<kI_2\}
	\end{equation}
\end{thm}

{\bf Proof.}
	Expressing the $k$-th Pedoe relation in terms of $A,a$, we have the following relation:
	
	\begin{equation}\label{Pedoe}
		d^2 =\frac{4Aa q + (A+a)^2}{A^2a^2}.
	\end{equation}
	
	Then, if we insert equations (\ref{a}),(\ref{A}) in (\ref{Pedoe}) and simplify, we get
	
	\begin{equation} \label{d4}
		d^{2}=-\frac{8\left(-kI_2+I_1^2\right)k^2}{4k^2I_2^2-12kI_1^2I_2+9I_1^4}=-\frac{8\left(-kI_2+I_1^2\right)k^2}{(2kI_2-3I_1^2)^2}
	\end{equation}
	
	Since $d^{2}$ should be positive, we have to solve the following inequality:
	
	$$-\frac{8\left(-kI_2+I_1^2\right)k^2}{(2kI_2-3I_1^2)^2}>0.$$
	Hence
	$$-kI_2+I_1^2<0$$
	So finally we have
	$$I_{1}^{2}<kI_{2}.$$
	
	We also know that (\ref{A}) should be negative, we have
	
	$$\frac{I_1q-\sqrt{q^2I_1^2-2kqI_2+3qI_1^2}}{k}<0,$$
	
	and
	
	$$I_1q<\sqrt{q^2I_1^2-2kqI_2+3qI_1^2}.$$
	Squaring both sides of the latter inequality, we get
	$$I_1^2q^2<q^2I_1^2-2kqI_2+3qI_1^2,$$
	which is equivalent to
	$$-2kqI_2+3qI_1^2>0.$$
	Hence
	$$I_1^2>\frac{2}{3}kI_2,$$
	and finally, we conclude that
	$$\frac{2k}{3}I_2<I_1^2<kI_2.$$
	The proof of Theorem \ref{areal1} is complete. \\

For convenience of referring in the sequel we present a relevant corollary of Theorem \ref{areal1}.

\begin{cor}\label{c3}
	For any pair $I_1, I_2$ such that  $\{I_1>0, I_2>0,\frac{2k}{3}I_2<I_1^2<kI_2\}$, the pair $(A,a),$  where
	\begin{equation}\label{a}
		a=\frac{I_1q+\sqrt{q^2I_1^2-2kqI_2+3qI_1^2}}{k},
	\end{equation}
	\begin{equation}\label{A}
		A=\frac{I_1q-\sqrt{q^2I_1^2-2kqI_2+3qI_1^2}}{k}.
	\end{equation}
	
	where $q=\tan^2\left(\frac{\pi}{k}\right)$
	satisfies the $k$-th Pedoe condition.
\end{cor}

As was mentioned in \cite{scta}, all bending invariants are symmetric polynomials of parent bends $A, a$, which implies the following conclusion underlying our approach.

\begin{cor}
	All bending invariants are algebraically expressible through $I_1, I_2$.
\end{cor} 

In particular, by a fundamental algebraic theorem on algebraic dependence of polynomials there exists an algebraic relation between $I_1, I_2$ and $I_3$. For $k=4$, such a relation is especially simple and follows from the formulas given in Theorem \ref{invariants} and corollary \ref{c2}. Namely, the third bending moment is expressed as a polynomial in the first two bending moments. The exact form of this relation is given below and a detailed proof can be found in \cite{dikh}.

\begin{ex} \label{thirdmomentrelation}
	With the above notations and assumptions one has:
	\begin{equation} \label{moment3byfirst2}
		I_{3}^{(4)}=\frac{3}{4}I_1I_2-\frac{1}{8}I_{1} ^{3}.
	\end{equation}
\end{ex}

\section{Mean values of poristic radii and curvatures} \label{sec4}

In this section we give an analytic solution to Steiner $k$-porism together with some of its consequences, which will be used to compute the mean values of poristic radii and curvatures and show that those mean values uniquely determine the radii of parent circles. \\

Let $(R,r,d)$ be a gauge of Steiner $k$-porism. Recall that the term {\it axis of porism} refers to the straight line through the centers of parent circles. Obviously, this line is well defined only in non-concentric case, i.e. if $d\neq 0$. In concentric case, any line though the common center of parent circles can be chosen as the axis of porism. Let us introduce a coordinate system with the origin at the center of the outer parent circle and $Ox$ axis along the axis of porism. Such a coordinate system will be called the {\it canonical coordinate system} of the porism considered. The main aim of this section is to give an exact formula for the radius $r(t)$ of poristic circle with the center $z(t)$ having the given polar angle $t$ in the canonical coordinate system. \\

We will also need the following general property of poristic Steiner chains which is geometrically obvious and was rigorously proved in \cite{bidi}.

\begin{cor} \label{poristicrange1}
	For a given pair of parent circles with the gauge $(R, r, d)$, the minimal and maximal possible values of poristic circles $r_i$ are
	$$r_* = \frac{R - d - r}{2}, r^* = \frac{R + d - r}{2},$$
	while the minimal and maximal values of poristic curvatures are
	$$b_* = \frac{2}{R-d-r}, b^* = \frac{2}{R+d-r},$$
	respectively. For any $r \in [r_*, r^*],$ the poristic family contains a circle of radius $r$.
\end{cor}

The next result will enable us to establish the monotonicity property of Steiner radii.

\begin{thm} \label{poristicradius}
	\cite{dikh} The radius $r(t)$ of a poristic circle with the center having a given polar angle $t$ in the canonical coordinate system is given by:
	\begin{equation} \label{keyformula1}
		r(t) = \frac{R^2 - 2dR\cos t + d^2 - r^2}{2(R + r - d\cos t)}.
	\end{equation}
\end{thm}

{\bf Proof.}
	We apply the cosine rule to the triangle formed by the centers $\Omega$ and $\omega$ of parent circles and the center $z(t)$ of the poristic triangle considered. From the very definition of Steiner chain follows that the sides of this triangle are $R - r(t)$, $r + r(t)$ and $d$. The result follows by noticing that the side $\vert\omega z(t)\vert$ is opposite to the angle $t$ and resolving the cosine rule with respect to $r(t)$. \\

This result will be used in the sequel as well as the following corollary which follows by inverting equation (\ref{keyformula1}).

\begin{cor} \label{polarangle}
	For any $\rho \in (r_*, r^*),$ there exist exactly two poristic circles with the radii equal to $\rho$ and their polar angles $t_{\pm}(\rho)$ are given by
	
	\begin{equation} \label{keyformula2}
		t_{\pm}(\rho) = \pm \cos^{-1} \Big(\frac{R^2 - r^2 + d^2 - 2(R+r)\rho}{2d(R-r)}\Big).
	\end{equation}
\end{cor}

\begin{rem}
	As was established earlier, for $\rho = r_*$ and $\rho = r^*$, such a circle is unique.
\end{rem}

The above formulas can be considered as an {\it analytic solution to Steiner porism}. We will also need some of their corollaries including the following general property of Steiner chains.

\begin{cor}\label{cor7}
	The radius $r(t)$ is monotonous in the interval $[0,\pi]$ and $[\pi,2\pi].$
\end{cor}

This follows by computing $r'(t)$ which appears equal to a constant multiple of $\sin(t)$.

\begin{rem}
	Using Theorem \ref{poristicradius} and Corollary \ref{polarangle} one can obtain several other results on Steiner chains. In particular, one can easily compute the (canonical) coordinates of the center $z(t)$.
\end{rem}

The above formulas enable us to compute the mean values of poristic radii and poristic curvatures. 

\begin{thm} \label{meanvalue}
	The mean value of radius $\tilde r$ of a poristic circle is given by:
	\begin{equation}
		\tilde r = \frac{1}{2}\left(2R-\sqrt{(R+r)^2-d^2}\right).
	\end{equation}
\end{thm}

{\bf Proof.}
	To find the mean value of poristic radius we need to evaluate the following integral
	\begin{equation}
		\frac{1}{2\pi}\int_{0}^{2\pi} r(t)\,dt, 
	\end{equation}
	where 
	\begin{equation*}
		r(t)=\frac{R^2-2dR\cos t+d^2-r^2}{2(R+r-d\cos t)}.
	\end{equation*}
	A direct computation shows that 
	\begin{equation}
		\frac{1}{2\pi}\int_{0}^{2\pi}\frac{R^2-2dR\cos t+d^2-r^2}{2R+2r-2d\cos t}\,dt=\frac{2R-\sqrt{(R+d+r)(R-d+r)}}{2},
	\end{equation}
	Calculating the integral, since $R>0, r>0, d>0, R+r>d$, we have
	\begin{align*}
		&\int_0^{2\pi}
		\frac{R^2-2dR\cos t+d^2-r^2}
		{2R+2r-2d\cos t}\,dt=\frac{1}{2}\int_0^{2\pi}
		\frac{R^2-2dR\cos t+d^2-r^2}
		{R+r-d\cos t}\,dt\\
		&=\frac{1}{2}\int_0^{2\pi}
		\left(2R+\frac{d^2-(R+r)^2}{R+r-d\cos t}
		\right)dt=2\pi R+
		\frac{d^2-(R+r)^2}{2}
		\cdot\frac{2\pi}{\sqrt{(R+r)^2-d^2}}\\
		&=2\pi R-\pi\sqrt{(R+r)^2-d^2}.
	\end{align*}
	
	Multiplying the evaluated integral by $\frac{1}{2\pi}$, we obtain the final result, which completes the proof. \\

In an analogous way we find the mean value of poristic curvatures. 

\begin{thm} \label{meancurvature}
	The mean value of curvature $\tilde b$ of poristic circles is given by:
	\begin{equation}
		\tilde b=\frac{1}{R}\left(1+\sqrt{\frac{(R+r)^2-d^2}{(R-r)^2-d^2}}\right)
	\end{equation}
\end{thm}

{\bf Proof.}
	
	We need to evaluate the integral
	\begin{equation}
		\frac{1}{2\pi}\int_{0}^{2\pi} b(t)\,dt
		=
		\frac{1}{2\pi}
		\int_{0}^{2\pi}
		\frac{2R+2r-2d\cos t}
		{R^2-2dR\cos t+d^2-r^2}\,dt.
	\end{equation}
	Direct computation yields
	\begin{equation*}
		\frac{1}{2\pi}\int_{0}^{2\pi} b(t)\,dt
		=\frac{\left(R^2+2Rr-d^2+r^2+
			\sqrt{(-d+R-r)(-d+R+r)(R+d+r)(R+d-r)}
			\right)}{R\sqrt{(-d+R-r)(-d+R+r)(R+d+r)(R+d-r)}}.
	\end{equation*}
	
	Let us evaluate the integral separately,
	
	\begin{align*}
		&\int_0^{2\pi}
		\frac{2R+2r-2d\cos t}
		{R^2-2dR\cos t+d^2-r^2}\,dt=2\int_0^{2\pi}
		\frac{R+r-d\cos t}{R^2-2dR\cos t+d^2-r^2}\,dt\\
		&=\frac{1}{R}\int_0^{2\pi}dt
		+\frac{(R+r)^2-d^2}{R}
		\int_0^{2\pi}
		\frac{dt}{R^2-2dR\cos t+d^2-r^2}=\frac{2\pi}{R}
		+\frac{2\pi\big((R+r)^2-d^2\big)}
		{R\sqrt{(R^2+d^2-r^2)^2-4d^2R^2}}\\
		&=\frac{2\pi}{R}\left(
		1+\frac{(R+r)^2-d^2}
		{\sqrt{\big((R-d)^2-r^2\big)
				\big((R+d)^2-r^2\big)}}
		\right),
	\end{align*}
	
	where we have used
	\[
	(R^2+d^2-r^2)^2-4d^2R^2
	=\big((R-d)^2-r^2\big)
	\big((R+d)^2-r^2\big).
	\]
	
	After multiplying the evaluated integral by $\frac{1}{2\pi}$ and simplification we finally get:
	
	$$\tilde b=\frac{1}{R}\left(1+\sqrt{\frac{(R+r)^2-d^2}{(R-r)^2-d^2}}\right),$$
	as was claimed. \\

Now, from the relations
$$\tilde r=\frac{1}{2}\left(2R-\sqrt{(R+r)^2-d^2}\right)$$
$$\tilde b=\frac{1}{R}\left(1+\sqrt{\frac{(R+r)^2-d^2}{(R-r)^2-d^2}}\right)$$
we can compute $R$,$r$ by $\tilde r$ and $\tilde b$.
To this end let us denote $\tilde r$ by $u$ and $\tilde b$ by $v$. Then inserting $d^2$ in $u$ and $v$, 
we get that
$$u=R-\frac{1}{2}\sqrt{(R+r)^2-(R-r)^2+4qRr}$$
$$u=R-\sqrt{Rr(q+1)}$$
and 
$$v=\frac{1+\frac{1}{4}\sqrt{4}\sqrt{\frac{(R+r)^2-(R-r)^2+4qRr}{qRr}}}{R}$$
$$v=\frac{1+\sqrt{\frac{q+1}{q}}}{R}$$

Finally we get the following system of equations

\begin{equation}
	\begin{cases}
		u=R-\sqrt{Rr(q+1)},\\[6pt]
		v=\dfrac{1+\sqrt{\dfrac{q+1}{q}}}{R}.
	\end{cases}
\end{equation}

Resolving it for $R$ and $r$ we get

$$R=\frac{1+\sqrt{\frac{q+1}{q}}}{v}$$
$$r=-\frac{-u^2v^2q+2\sqrt{\frac{q+1}{q}}\,quv+2quv-2\sqrt{\frac{q+1}{q}}\,q-2q-1}
{qv\left(1+\sqrt{\frac{q+1}{q}}\,q+\sqrt{\frac{q+1}{q}}+q\right)}.$$

To obtain a feasibility criterion in terms of $u$ and $v$ we substitute the above 
expressions in the Pedoe relation for $R, r,$
which gives

\[
\begin{aligned}
	d^2={}&\frac{1-uv}
	{v^2(q+1)^2\left(2q\sqrt{\frac{q+1}{q}}+2q+1\right)}
	\Bigg[
	-qu^3v^3
	+\left(4q\sqrt{\frac{q+1}{q}}+3q\right)u^2v^2
	\\[4pt]
	&+\left(
	8q^3\sqrt{\frac{q+1}{q}}
	+8q^3
	+12q^2\sqrt{\frac{q+1}{q}}
	+16q^2
	-4q\sqrt{\frac{q+1}{q}}
	+q-4
	\right)uv
	\\[4pt]
	&-24q^3\sqrt{\frac{q+1}{q}}
	-24q^3
	-44q^2\sqrt{\frac{q+1}{q}}
	-56q^2
	\\[4pt]
	&-16q\sqrt{\frac{q+1}{q}}
	-35q-4
	\Bigg].
\end{aligned}
\]

This yields the following feasibility criterion in terms of the mean values of poristic radii and curvatures.

\begin{cor}
	In order that a pair $(u,v)$ could serve as the mean values of radii and curvatures of
	a Steiner porism of order $k$, the latter expression should be non-negative. 
\end{cor}

\section{Concluding remarks} \label{sec5}

It is now natural to search for generalizations of our results which would yield feasibility criterion for any Steiner chains of arbitrary length. To this end we need to compute the first $k-1$ invariant moments of curvatures in general case and apply our feasibiity criterion in terms of the first two invariants combined with the formulas for the mean values of radii and curvatures. This would enable us to solve further problems concerned with the Steiner porism.\\

In particular, one can use the explicit formulas for the invariant bending moments to compute the canonical coordinates of the centres of axial symmetric chain. As is easy to realize, this reduces to computing the intersections of pairs of quadrics, which can be done explicitly. This in turn can be used to solve the feasibility problem for the invariants introduced in \cite{lamawi}. \\

Finally, it would be interesting to compare our results with the necessary solvability conditions of DFP given in \cite{mazy}. \\

\section*{Author contribution}
The author confirms the sole responsibility for the conception of the study,
presented results and manuscript preparation.

\section*{Conflict of interest}
Authors state no conflict of interest.

	\bigskip
	
	Authors' e-mails and addresses:
	
	ana.diakvnishvili.1@iliauni.edu.ge
	
	Ilia State University,
	
	Ilia Chavchavadze Ave. N45; 0179; Tbilisi, Georgia
	
\end{document}